\documentclass[11pt,a4paper]{article}
\usepackage[T1]{fontenc}
\usepackage{lmodern,amsmath,amssymb,amsthm,mathtools}
\usepackage[a4paper,top=25mm,bottom=24mm,left=26mm,right=26mm,headsep=6mm,headheight=14pt,footskip=10mm]{geometry}
\usepackage[expansion=false]{microtype}
\usepackage{enumitem,fancyhdr,booktabs,array}
\usepackage[hidelinks,bookmarksnumbered=true]{hyperref}
\hypersetup{pdftitle={The Multiparameter Soria Conjecture},pdfsubject={Sharp logarithmic estimates and differentiation for monomial rectangles},pdfkeywords={Soria conjecture, maximal operators, differentiation, monomial rectangles}}
\setlist{itemsep=2pt,topsep=4pt}
\allowdisplaybreaks[2]
\numberwithin{equation}{section}
\newtheorem{theorem}{Theorem}[section]
\newtheorem{lemma}[theorem]{Lemma}
\newtheorem{corollary}[theorem]{Corollary}
\newtheorem{proposition}[theorem]{Proposition}
\newtheorem{conjecture}[theorem]{Conjecture}
\newcommand{\R}{\mathbb R}
\newcommand{\T}{\mathbb T}
\newcommand{\Z}{\mathbb Z}
\newcommand{\cR}{\mathcal R}
\newcommand{\1}{\mathbf 1}
\newcommand{\dd}{\,\mathrm d}
\newcommand{\rank}{\operatorname{rank}}
\newcommand{\diam}{\operatorname{diam}}
\newcommand{\av}[1]{\frac{1}{|#1|}\int_{#1}}
\newcommand{\pos}{(0,\infty)^n}
\newcommand{\orth}{[0,\infty)^n}
\newcommand{\Ph}{\Phi_{d(V)}}
\newcommand{\halo}{\mathcal H_A}
\newcommand{\step}[1]{\par\smallskip\noindent\textit{#1.}\enspace}
\title{\vspace{-1.5em}\bfseries The Multiparameter Soria Conjecture}
\author{Fengyou Sun, Jiecheng Chen, Dashan Fan, Junyan Zhao}
\date{}
\begin{document}
\maketitle
\begin{abstract}
In this paper, we study the multi-parameter Soria conjecture proposed in~\cite{companion}. We prove that for the differentiation basis of $k$-parameter monomial rectangles
\[
\bigl[s_1^{a_{11}}\cdots s_k^{a_{1k}},\ldots,s_1^{a_{n1}}\cdots s_k^{a_{nk}}\bigr]
\]
with $s_1,\ldots,s_k>0$ and $a_{ij}>0$ for all $i,j$, if the exponent matrix $A=(a_{ij})_{n\times k}$ has rank $k$, where $1\le k\le n$, then the corresponding maximal operator is of weak type $L(\log L)^{k-1}$. In fact, we study a more general setting.
\end{abstract}


\section{Introduction and main statements}\label{sec:one}

The theorem of Jessen, Marcinkiewicz and Zygmund~\cite{JMZ1935} identifies $L(\log L)^{n-1}$ as a differentiation class for all axis-parallel rectangles in $\R^n$. How many logarithms can one save when the sides are linked? Zygmund's question~\cite{Zygmund1967} and Soria's examples~\cite{Soria1986} show the importance of the form of those links. Covering methods for such problems were developed in \cite{CordobaFefferman1975,CordobaFefferman1977,FeffermanPipher2005,Stokolos2005}.

For one coordinatewise nondecreasing relation, Martikainen~\cite{Martikainen2026} proves the saving of one logarithm in all dimensions $n\ge3$. For Soria's four sides $(s,t,(st)^{1/2},(st^2)^{1/3})$ he obtains the weak exponent $3/2$. We obtain the sharp exponent $1$ for these sides as part of a classification of real monomial families. Throughout, the underlying measure is Lebesgue measure.

\subsection{The multiparameter question}
We consider Conjecture~5.1 in the original version of the companion manuscript by Sun, Fan, Zhao and Chen~\cite{companion}. For integers $n,k\ge1$ and $A=(a_{ij})\in\R^{n\times k}$, set
\[
 V=A\R^k,\qquad r=\dim V=\rank A,\qquad
 \ell_i(t)=\prod_{j=1}^{k} t_j^{a_{ij}}\quad(t\in(0,\infty)^k).
\]
The vector of base-two logarithms of the $\ell_i$ is $A(\log_2 t_j)_j$, so precisely the vectors of $V$ occur. Let $\cR_A$ consist of all translates of $\prod_i(0,\ell_i(t))$ and define
\[
 M_A f(x)=\sup_{\substack{x\in R\\ R\in\cR_A}}\av{R}|f(y)|\dd y,
 \qquad \Phi_d(u)=u(1+\log^+u)^d\quad(u>0),\qquad \Phi_d(0)=0.
\]
Here $d\ge0$, $\log$ is natural, and the positive parts of logarithms are set equal to zero at zero. The maximal operators over open rectangles are uncentered. Their strict superlevel sets are open. Write $C_n,c_n$ for positive constants depending only on $n$, allowed to change between occurrences. The notation $\lesssim_n$ and $\asymp_n$ uses only such constants.

For strictly positive entries and $\rank A=k$, the conjecture asks whether
\begin{equation}\label{eq:question}
 |\{M_A f>\lambda\}|\le C_A\int_{\R^n}\Phi_{k-1}(|f|/\lambda)\dd x
 \qquad(\lambda>0).
\end{equation}
The original version of~\cite{companion} treats $k=1,2$. We prove \eqref{eq:question} for all $k$ with $C_n$ in place of $C_A$. Section~\ref{sec:upper} adapts the finite argument of the extended version of~\cite{companion} using dyadic averaging operators and allows ties in coordinate comparisons to be split.

\subsection{The rank alternative}
Define
\begin{equation}\label{eq:alternative}
 d(V)=
 \begin{cases}
 r-1,& V\cap\orth\ne\{0\},\\
 r,& V\cap\orth=\{0\}.
 \end{cases}
\end{equation}
For $t>1$ let $\halo(t)=\sup_{0<|E|<\infty}|\{M_A\1_E>1/t\}|/|E|$, with the supremum over measurable sets. This is the indicator halo function.

\begin{theorem}[Real exponents]\label{thm:real-rank}
For every real $A$, every measurable $f$ and every $\lambda>0$,
\begin{equation}\label{eq:real-rank}
 |\{M_A f>\lambda\}|\le C_n\int_{\R^n}\Ph(|f|/\lambda)\dd x .
\end{equation}
Moreover,
\begin{equation}\label{eq:halo}
 c_n\Ph(t)\le\halo(t)\le C_n\Ph(t) \qquad(t>1).
\end{equation}
Consequently, if a nonnegative nondecreasing gauge $\Psi$ vanishing at zero replaces $\Ph$ in \eqref{eq:real-rank} with a finite constant $C$, then $C\Psi(t)\ge c_n\Ph(t)$ for every $t>1$. Tests on indicators suffice for this necessity.
\end{theorem}

\begin{corollary}[Conjecture 5.1 of the companion manuscript]\label{cor:positive}
If $a_{ij}>0$ for all $i,j$ and $\rank A=k$, then \eqref{eq:question} holds with a dimensional constant. The exponent $k-1$ is optimal even on indicators.
\end{corollary}
\begin{proof}
$A(1,\ldots,1)^{\mathsf T}$ is strictly positive, so $d(V)=k-1$. Apply Theorem~\ref{thm:real-rank}.
\end{proof}

The distinction between a nonnegative and a strictly positive direction matters for differentiation. A Young function here is finite, nondecreasing and convex on $[0,\infty)$, vanishes at zero and is unbounded. We say $f\in L^\Psi_{\rm loc}$ if $f$ is measurable and on every bounded cube $\Psi(|f|/c)$ is integrable for some $c>0$.

\begin{theorem}[Sharp differentiation criterion]\label{thm:diff}
Suppose $V\cap\pos\ne\varnothing$. For a Young function $\Psi$, the family $\cR_A$ differentiates $L^\Psi_{\rm loc}(\R^n)$ in the strong sense of \eqref{eq:strong} if and only if
\begin{equation}\label{eq:liminf}
 \liminf_{u\to\infty}\frac{\Psi(u)}{\Phi_{r-1}(u)}>0.
\end{equation}
If this fails, there is a nonnegative, finite, $\Z^n$-periodic function $f$ with $\int_{[0,1]^n}\Psi(cf)<\infty$ for every $c>0$ whose upper derivative is infinite at every point. There is also a compactly supported example with the same divergence throughout $[0,1]^n$.
\end{theorem}

\step{Plan of proof}
Section~\ref{sec:sharp} proves the lower estimates. A zero-sum slice gives equal-volume rectangles. When the orthant is missed, a weighted zero-sum identity holds on all of $V$ and a finite dyadic construction recovers the additional logarithm. Section~\ref{sec:diff} derives the differentiation criterion. Section~\ref{sec:sign} relates the exponent to affine separation and formulates an estimate for nonlinear families. Section~\ref{sec:upper} proves both upper estimates. Its central step bounds intersections of rectangles whose vectors of logarithms of successive average ratios have close projections. Only $r-1$ coordinates of the projection are free at a given height in the positive case.

\section{Geometry and sharpness}\label{sec:sharp}
\subsection{Three illustrations}

\step{The six-side family}
For $(s,t,u,st,su,tu)$ the rows are the three standard coordinate vectors of $\R^3$ and their three pairwise sums. They span $\R^3$ and $A(1,1,1)^{\mathsf T}>0$ coordinatewise. The endpoint is $L(\log L)^2$. The exponent matrix $A$ has zeros, but $A(I+\mathbf 1\mathbf 1^{\mathsf T})$ has strictly positive entries and the same image, since the right factor is invertible. More generally, given a basis $v,w_2,\ldots,w_r$ of $V$ with $v>0$, the vectors $v,v+\epsilon w_2,\ldots,v+\epsilon w_r$ form a strictly positive basis for small $\epsilon>0$.

\step{A fixed side}
For $(s,1,t,st)$ the log-side vectors are $(a,0,b,a+b)$. Taking $a=b=1$ gives $(1,0,1,2)$ in this rank-two space. The sharp maximal endpoint is $L\log L$. The fixed side prevents contraction in all coordinates.

\step{No nonnegative direction}
For $(s,s^{-1})$, the space $\R(1,-1)$ has rank one and misses the nonnegative orthant except at zero. The exponent is one. Thus full column rank alone does not imply the saving of a logarithm.

\subsection{A centered-rectangle test}
Write $\mathbf 1=(1,\ldots,1)$, $H=V\cap\mathbf 1^\perp$ and $b=\dim H$. We use $\|\cdot\|_p$ for the ordinary finite-dimensional norms.

\begin{theorem}[Centered lower bound]\label{thm:center}
For every $t>1$,
\[
 \halo(t)\ge c_n\,t(1+\log t)^b.
\]
In particular, if $V$ contains a nonzero nonnegative vector, any bound
\begin{equation}\label{eq:gauge}
 |\{M_A f>\lambda\}|\le C\int_{\R^n}\Psi(|f|/\lambda)\dd x
\end{equation}
on indicators with $\Psi(0)=0$ forces $C\Psi(t)\ge c_n\Phi_{r-1}(t)$ for $t>1$.
\end{theorem}
\begin{proof}
Let $W:\R^b\to H$ be a linear Euclidean isometry onto $H$ and put $z(j)=Wj$. Then
\begin{equation}\label{eq:iso}
 \|z(j)\|_1\ge n^{-1/2}\|j\|_1,\qquad
 \|z(j)\|_\infty\le\sqrt n\,\|j\|_\infty.
\end{equation}
For any real $m\ge1$ take $J_m=\{j\in\Z^b:\|j\|_\infty\le m/(2\sqrt n)\}$, with $J_m=\{0\}$ if $b=0$. Then $N_m=\#J_m\asymp_n m^b$. For each $j$ take the centered open rectangle $R_j$ with sides $2^{z_i(j)}$. All contain $E_m=(-2^{-m-1},2^{-m-1})^n$ because $|z_i(j)|\le m/2$. Put $T=2^{nm}$. Since $\sum_i z_i(j)=0$,
\begin{equation}\label{eq:common}
 |R_j|=1,\qquad |E_m|=T^{-1},\qquad \av{R_j}\1_{E_m}=T^{-1}.
\end{equation}
The identity $\min(a,b)=(a+b-|a-b|)/2$ yields
\begin{equation}\label{eq:paircenter}
 |R_j\cap R_l|=2^{\sum_i\min(z_i(j),z_i(l))}
             =2^{-\|z(j)-z(l)\|_1/2}.
\end{equation}
Thus $F_m=\sum_{j\in J_m}\1_{R_j}$ satisfies
\[
 \int F_m=N_m,\qquad
 \int F_m^2\le N_m\sum_{q\in\Z^b}2^{-\|q\|_1/(2\sqrt n)}\le C_n N_m .
\]
Cauchy--Schwarz on $U_m=\bigcup_{j\in J_m}R_j$ gives
\begin{equation}\label{eq:union}
 |U_m|\ge \frac{(\int F_m)^2}{\int F_m^2}\ge c_n N_m,\qquad
 \frac{|U_m|}{|E_m|}\ge c_n T(1+\log T)^b .
\end{equation}
For $t\ge2^{n+1}$ choose $T=t/2$. The level $1/t$ is strictly below $1/T$, so
\begin{equation}\label{eq:strict}
 \halo(t)\ge |U_m|/|E_m|\ge c_n\,t(1+\log t)^b .
\end{equation}
At smaller heights test on an admissible rectangle itself, giving $\halo(t)\ge1$. Finally, the coordinate sum is not identically zero on $V$ whenever $V$ contains a nonzero nonnegative vector, so $b=r-1$ in that case.
\end{proof}

\subsection{A weighted slice when the orthant is missed}
If $V\subset\mathbf 1^\perp$, the preceding test already gives $b=r$. In general, when $V\cap\orth=\{0\}$, a positive weight vector perpendicular to $V$ will be used to choose dyadic depths. The next lemma realizes those depths by repeating dyadic intervals without changing their relative averages.

For a vector $\mathbf d$ of nonnegative integers let $\mathcal D_{\mathbf d}$ partition $I^n$, where $I=[0,1)$, into half-open dyadic rectangles with sides $2^{-d_i}$. Write $\mathcal A_{\mathbf d}g$ for the function equal to the average of $g$ on each such rectangle.

\begin{lemma}[Realization by dyadic subdivisions]\label{lem:cap-pad}
Let $z$ run over a finite nonempty subset of $V$. Let $\mathbf d(z)$ be vectors of nonnegative integers satisfying
\[
 d_i(z)<d_i(z')\quad\Longrightarrow\quad z_i<z'_i .
\]
For every measurable $E\subset I^n$ there are a bounded cube $B_0$ and a measurable $\widehat E\subset B_0$ with $|\widehat E|/|B_0|=|E|$ such that for $0<\alpha<1$,
\[
 \frac{|\{M_A\1_{\widehat E}>2^{-n}\alpha\}\cap B_0|}{|B_0|}
 \ge \big|\{x\in I^n:\max_z\mathcal A_{\mathbf d(z)}\1_E(x)>\alpha\}\big| .
\]
\end{lemma}
\begin{proof}
Put $N=\max_{i,z}d_i(z)$. Choose $L>0$ so that $L$ times every nonzero absolute coordinate gap in the given set exceeds $N+2$. Choose a positive integer $B$ so large that $k_i(z)=\lceil B+Lz_i\rceil>N$ for all $i,z$, and put $B_0=[0,2^B)^n$.

In coordinate $i$, designate some generations of bisection so that exactly $d_i(z)$ designated generations occur among the first $k_i(z)$. Indeed, when $z_i$ increases the counts are nondecreasing, and ties give equal counts. The first cut and successive distinct cuts leave more than $N$ places each. Put the required increase of the count in each gap.

We construct $\pi_i:[0,2^B)\to I$. Assign $I$ to the initial interval. If a physical interval $J$ has been assigned the interval $K\subset I$, assign to the two children of $J$ the left and right halves of $K$ at a designated generation, and assign $K$ itself to both children otherwise. At depth $\max_z k_i(z)$ map each interval affinely and increasingly onto its assigned interval. Working backwards from that depth gives
\[
 \frac{|J\cap\pi_i^{-1}(H)|}{|J|}=\frac{|K\cap H|}{|K|}
 \quad\text{for every measurable }H\subset I.
\]
Indeed, averaging the two child ratios either joins the halves of $K$ or repeats the same ratio.

Take $\pi=(\pi_i)_i$ and $\widehat E=\pi^{-1}(E)$. The map is affine and invertible on each of finitely many smallest cells, so inverse images of Lebesgue measurable sets are measurable. By Fubini the same relative-volume identity holds on products of assigned intervals. Applied on $B_0$ it gives $|\pi^{-1}(H)|=|B_0||H|$ for measurable $H\subset I^n$. Applied on any tile $T$ of depths $\mathbf k(z)$ in $B_0$ it gives
\[
 \av{T}\1_{\widehat E}(y)\dd y
   =(\mathcal A_{\mathbf d(z)}\1_E)(\pi(x))\qquad(x\in T).
\]
The map is common to all tested shapes, so this identity passes to their maximum. The tile has side lengths $2^{B-k_i(z)}\in(2^{-Lz_i-1},2^{-Lz_i}]$. Its concentric open enlargement to sides $2^{-Lz_i}$ belongs to $\cR_A$ since $-Lz\in V$, and costs at most $2^n$ in volume. Apart from the finitely many tile boundaries the enlarged box contains each point of $T$. The strict level inequality follows.
\end{proof}

\begin{proposition}\label{prop:miss}
If $V\cap\orth=\{0\}$, then $\halo(t)\ge c_n\Phi_r(t)$ for all $t>1$.
\end{proposition}
\begin{proof}
Minimize $\|x-P_Vx\|_2^2$ on the compact simplex $\{x\ge0:\sum_i x_i=1\}$, with $P_V$ the orthogonal projection. At a minimizer $x_0$, $\rho=x_0-P_Vx_0\ne0$. Differentiating toward each vertex gives $\rho_i\ge\langle\rho,x_0\rangle=\|\rho\|_2^2>0$. Hence $D=\operatorname{diag}(\rho_i)$ is invertible and $DV\subset\mathbf 1^\perp$.

Choose a linear Euclidean isometry $W:\R^r\to DV$ onto $DV$. For an integer $m\ge1$ take the same index set as in Theorem~\ref{thm:center}, now with $b=r$. Put $y(j)=Wj$, $z(j)=D^{-1}y(j)$ and
\[
 d_i(j)=m+\lfloor y_i(j)\rfloor,\qquad
 0\le d_i(j)\le2m,\qquad nm-n\le\sum_i d_i(j)\le nm .
\]
The order condition of Lemma~\ref{lem:cap-pad} follows from $\rho_i>0$. Put
\[
 E=[0,2^{-2m})^n,\qquad R_j=\prod_i[0,2^{-d_i(j)}).
\]
Then $E\subset R_j$, $|E|=2^{-2nm}$ and $2^{-nm}\le |R_j|\le2^{-nm+n}$. The average of $\1_E$ on $R_j$ is at least $2^{-nm-n}$. Writing $\mathbf d(j)=(d_i(j))_i$, we have
\begin{align*}
 |R_j\cap R_l|
 &=\sqrt{|R_j|\,|R_l|}\,2^{-\|\mathbf d(j)-\mathbf d(l)\|_1/2}\\
 &\le C_n 2^{-nm}2^{-\|j-l\|_1/(2\sqrt n)}.
\end{align*}
Indeed, if $S_j=\sum_i d_i(j)$, then
\[
 \sum_i\max\{d_i(j),d_i(l)\}
 =\frac{S_j+S_l+\|\mathbf d(j)-\mathbf d(l)\|_1}{2},
\]
which gives the first equality. Rounding loses at most $n$ in the $\ell^1$ distance in \eqref{eq:iso}. The same $L^2$ estimate and Cauchy--Schwarz argument as in \eqref{eq:union} give $|\bigcup_jR_j|\ge c_n m^r2^{-nm}$.

Apply Lemma~\ref{lem:cap-pad} at $\alpha=2^{-nm-n-1}$. At $t_m=2^{nm+2n+1}$ this gives $\halo(t_m)\ge c_n m^r 2^{nm}$. Since $t_{m+1}/t_m=2^n$, monotonicity extends the bound to all $t\ge t_1$ after adjusting $c_n$. Use $\halo(t)\ge1$ below $t_1$. This includes $V=\{0\}$ with the singleton convention. The choice of $L$ may depend on $V$, but the volume cost and all constants in the conclusion are dimensional.
\end{proof}

Together the two constructions prove the lower half of \eqref{eq:halo}. Testing a putative gauge estimate on $f=\1_E$ at $\lambda=1/t$ now gives the necessity in Theorem~\ref{thm:real-rank}.

\section{Differentiation and optimality of the Orlicz class}\label{sec:diff}
\subsection{Simultaneous contraction}
Write $A_R f=|R|^{-1}\int_R f$. The shrinking averages at $x$ use all $R\in\cR_A$ containing $x$ with $\diam R\to0$.

\begin{lemma}\label{lem:shrink}
The family has arbitrarily small rectangles at every point if and only if $V$ contains a strictly positive vector.
\end{lemma}
\begin{proof}
An admissible rectangle of diameter less than one has a strictly negative log-side vector. Its negative belongs to $V$. Conversely, given $v\in V$ with $v_i>0$, set
\begin{equation}\label{eq:contract}
 D_h=\operatorname{diag}(2^{-hv_1},\ldots,2^{-hv_n}),\qquad
 \sigma=\sum_i v_i.
\end{equation}
This map changes the log-side vector of a rectangle from $z\in V$ to $z-hv\in V$, scales volumes by $2^{-h\sigma}$ and contracts every side as $h\to\infty$. Translates give the assertion at every point.
\end{proof}

\subsection{Strong differentiation}
\begin{proposition}\label{prop:pos}
Suppose $V\cap\pos\ne\varnothing$. For every $f\in L(\log L)^{r-1}_{\rm loc}(\R^n)$,
\begin{equation}\label{eq:strong}
 \lim_{\substack{\diam R\to0\\R\in\cR_A,\ x\in R}}
 \av{R}|f(y)-f(x)|\dd y=0\qquad\text{for almost every }x.
\end{equation}
\end{proposition}
\begin{proof}
Set $d=r-1$ and take an everywhere finite measurable representative. Write $\mathcal O f(x)$ for the limit as $\delta\downarrow0$ of the supremum of $A_R|f-f(x)|$ over $x\in R\in\cR_A$ with $\diam R<\delta$. The supremum is measurable. For each fixed $x$, averages of $|f-f(x)|$ vary continuously in the center and positive side lengths by local integrability. The constraints $x\in R$ and $\diam R<\delta$ are open, so one may use rational centers and a countable dense subset of $V$. For fixed $R$ the map $a\mapsto A_R|f-a|$ is Lipschitz. We can take the limit through $\delta=1/j$ since the suprema decrease as $\delta$ decreases.

Fix a bounded cube $Q$, $\eta>0$ and $\epsilon>0$. Choose $g\in C_c(\R^n)$ such that
\begin{equation}\label{eq:approx}
 h=(f-g)\1_{2Q},\qquad \int_{\R^n}\Phi_d(|h|/\eta)\dd x<\epsilon ,
\end{equation}
where $2Q$ is the concentric double of $Q$. Indeed $\Phi_d(au)\le C_{a,d}\Phi_d(u)$ for every fixed $a>0$. First truncate $f$ on $2Q$, using dominated convergence at scale $2/\eta$. Approximate the bounded truncation in $L^1$ by uniformly bounded continuous functions of compact support, for instance by convolution. The ratio $\Phi_d(u)/u$ is bounded on bounded positive intervals. Convexity applied to the two errors with the factor $2/\eta$ gives \eqref{eq:approx}.

For $x\in Q$ all sufficiently small rectangles through $x$ are in $2Q$. On them
\[
 A_R|f-f(x)|\le A_R|g-g(x)|+M_Ah(x)+|h(x)|.
\]
The first term tends to zero by continuity. By \eqref{eq:real-rank}, proved in Section~\ref{sec:upper}, and $\Phi_d(1)=1$,
\[
 |\{x\in Q:\mathcal O f(x)>2\eta\}|
 \le |\{M_Ah>\eta\}|+|\{|h|>\eta\}|<(C_n+1)\epsilon.
\]
Let $\epsilon\downarrow0$, take $\eta=1/j$ and exhaust $\R^n$ by cubes. This proves \eqref{eq:strong} and hence $A_R f\to f(x)$ almost everywhere.
\end{proof}

\subsection{Finite witnesses and deterministic translations}

In Theorem~\ref{thm:center} we may take every real $T\ge2^n$ by choosing $m=(\log_2 T)/n$. When $V\cap\pos\ne\varnothing$, put $d=r-1$. Apply \eqref{eq:contract} to the entire configuration and then translate it into $(0,1)^n$. With $E^0$ the transformed input and $U^0$ the union of the transformed rectangles $R_j^0$, we have
\begin{equation}\label{eq:pattern}
 E^0\subset R_j^0,\qquad
 \frac{|E^0|}{|R_j^0|}=\frac1T,\qquad
 \frac{|U^0|}{|E^0|}\ge c_n\Phi_d(T).
\end{equation}
Since the family is finite, the union can be made arbitrarily small in diameter. We work on $\T^n=\R^n/\Z^n$ with normalized volume. Translates of the pattern are taken modulo one. A witness of diameter less than $1/2$ projects injectively, and at any point of its image it lifts to an admissible box through any chosen representative of that point. This preserves averages of periodic functions.

\begin{lemma}[Deterministic translation]\label{lem:move}
For measurable $U,W\subset\T^n$ there exists $y\in\T^n$ with
$|W\setminus(U+y)|\le (1-|U|)|W|$.
\end{lemma}
\begin{proof}
The convolution $K=\1_W*\1_{-U}$ on the torus satisfies
\[
 K(y)=\int_{\T^n}\1_W(x)\1_U(x-y)\dd x=|W\cap(U+y)|,\qquad
 \int_{\T^n}K(y)\dd y=|W||U|
\]
by Fubini. It is continuous by continuity of translations in $L^1$. Its maximum is at least its integral since the torus has volume one. At a maximizer, subtract $K(y)$ from $|W|$. One may choose the lexicographically first maximizer in $[0,1]^n$ by minimizing successive coordinates on compact sets.
\end{proof}

\subsection{Divergence at every point}

\begin{proposition}\label{prop:neg}
Let $\Psi$ be a Young function. Assume $V\cap\pos\ne\varnothing$, $r\ge2$, and
$\liminf_{u\to\infty}\Psi(u)/\Phi_{r-1}(u)=0$.
For any $\epsilon>0$ there exists a finite, nonnegative, periodic $f$ such that
\[
 \int_{\T^n}\Psi(f)\le\epsilon,\qquad
 \int_{\T^n}\Psi(cf)<\infty\quad(c>0),\qquad
 \lim_{\delta\downarrow0}\ 
 \sup_{\substack{x\in R\in\cR_A\\\diam R<\delta}} A_R f=+\infty
 \quad(x\in\R^n).
\]
\end{proposition}
\begin{proof}
Set $d=r-1$ and $\epsilon_m=\epsilon 2^{-m-1}$ for integers $m\ge1$. Choose a real $a_m\ge1$ so large that $2e^{-a_m}(1+\Psi(m^2))\le\epsilon_m$. Next choose $T_m\ge2^n$ large enough that
\begin{equation}\label{eq:choice}
 \frac{(a_m+1)\Psi(m^2 T_m)}{c_n\Phi_d(T_m)}\le\epsilon_m ,
\end{equation}
using the constant in \eqref{eq:pattern}. Indeed, for fixed $m$ take $T=u/m^2$ along a sequence $u\to\infty$ with $\Psi(u)/\Phi_d(u)\to0$. Then $\Phi_d(u)/\Phi_d(T)\to m^2$. This choice only needs a subsequence.

Use \eqref{eq:pattern} at $T_m$ with diameter less than $2^{-m}$. Apply Lemma~\ref{lem:move} successively to $U^0$ and the currently uncovered part of $\T^n$. After $N_m=\lceil a_m/|U^0|\rceil$ steps, let $C_m$ be the union of the translated copies of $U^0$ and $G_m$ the union of the corresponding copies of $E^0$. Then
\[
 |\T^n\setminus C_m|\le(1-|U^0|)^{N_m}\le e^{-a_m},
 \qquad |G_m|\le N_m|E^0|\le\frac{a_m+1}{c_n\Phi_d(T_m)} .
\]
The last inequality uses $|U^0|\le1$. By outer regularity there is an open $O_m\supset\T^n\setminus C_m$ of measure less than $2e^{-a_m}$. Define
\[
 h_m=\max\{mT_m\1_{G_m},\,m\1_{O_m}\},\qquad f=\sup_{m\ge1} h_m .
\]
For $0<c\le m$, monotonicity and \eqref{eq:choice} give
\begin{equation}\label{eq:modular}
 \int_{\T^n}\Psi(c h_m)
 \le |G_m|\Psi(m^2T_m)+|O_m|\Psi(m^2)\le 2\epsilon_m .
\end{equation}
For arbitrary fixed $c>0$ the remaining indices $m<c$ are finite in number and each $h_m$ is bounded. For finite maxima $\Psi(c\max_{m\le M}h_m)\le\sum_{m\le M}\Psi(c h_m)$. Monotone convergence proves both integral assertions. Convexity and unboundedness give a linear lower bound for $\Psi$ at infinity, so $f$ is integrable on a period. Redefine it to be zero on its periodic null set of infinite values. This leaves every rectangle integral unchanged.

At $x\in C_m$ a translated witness through $x$ contains its corresponding input copy, giving $A_R f\ge mT_m/T_m=m$. At every other point the open set $O_m$ contains a sufficiently small admissible rectangle through $x$ by Lemma~\ref{lem:shrink}, and $f\ge m$ almost everywhere there. In either case the diameter can be taken below $2^{-m}$. Lifting proves the conclusion at every point of $\R^n$.
\end{proof}

\begin{proof}[Completion of Theorem~\ref{thm:diff}]
Condition \eqref{eq:liminf} gives eventual domination of $\Phi_{r-1}$ up to a constant. The scaling inequality used in \eqref{eq:approx} then gives $L^\Psi_{\rm loc}\subset L^{\Phi_{r-1}}_{\rm loc}$, so Proposition~\ref{prop:pos} applies. For $r=1$ the condition is automatic because $\Psi(u)/u$ is nondecreasing and eventually positive. Otherwise failure of \eqref{eq:liminf} gives Proposition~\ref{prop:neg}. Multiplication by $\1_{(-1,2)^n}$ preserves all sufficiently small witness averages at every point of $[0,1]^n$ and gives compact support.
\end{proof}

\section{Affine comparisons for general side lengths}\label{sec:sign}
For nonempty $\Lambda\subset(0,\infty)^n$ let $\cR(\Lambda)$ consist of all translates of open axis-parallel rectangles with side vectors in $\Lambda$, and let $M_\Lambda$ be the corresponding maximal operator.

\begin{conjecture}[Pairwise signs]\label{conj:sign}
Let $1\le k\le n$ and fix points $p_1,\ldots,p_n$ affinely spanning $\R^{k-1}$. Suppose that for every $\ell,\ell'\in\Lambda$ some affine function $L$ on $\R^{k-1}$ satisfies
\begin{equation}\label{eq:signs}
 L(p_i)>0\ \text{if }\ell_i'>\ell_i,\qquad
 L(p_i)<0\ \text{if }\ell_i'<\ell_i.
\end{equation}
Then, for all measurable $f$ and all $\lambda>0$,
\begin{equation}\label{eq:signbound}
 |\{M_\Lambda f>\lambda\}|\le C_n\int_{\R^n}\Phi_{k-1}(|f|/\lambda)\dd x.
\end{equation}
\end{conjecture}

Equal sides impose no condition. The affine function may change with the pair. For fixed spanning points, the exponent in such a general estimate cannot be lowered. Indeed the space of vectors $(L(p_i))_{i=1}^n$ is $k$-dimensional and contains $\mathbf 1$. Taking its coordinatewise base-two exponential gives a family satisfying \eqref{eq:signs}, to which Theorem~\ref{thm:center} applies.

\subsection{The least dimension for a monomial family}

\begin{proposition}\label{prop:least}
For $\Lambda=2^V=\{(2^{z_i})_i:z\in V\}$ the least possible $k$ in the hypothesis of Conjecture~\ref{conj:sign} is $d(V)+1$.
\end{proposition}
\begin{proof}
In this proof $2^z$ denotes coordinatewise exponentiation. First suppose $v\in V$ is strictly positive. The coordinate forms
\begin{equation}\label{eq:normforms}
 \beta_i(z)=z_i/v_i
\end{equation}
span $V^*$, since their common kernel is zero. They affinely span the hyperplane $\{\beta\in V^*:\beta(v)=1\}$, since any linear combination lying there has coefficients summing to one. Identify this hyperplane with $\R^{r-1}$ and take $p_i$ to represent $\beta_i$. Evaluation at $z'-z$ is affine there and realizes \eqref{eq:signs}. Hence $k=r$ works.

If $0\ne v\in V\cap\orth$, choose $a\in V^*$ with $a(v)=1$ and put $B_\epsilon z=z+\epsilon a(z)\mathbf 1$. For all sufficiently small $\epsilon>0$ this map is injective on $V$ and $B_\epsilon v>0$. Choose one vector for each of the finitely many sign patterns in $V$. A single small $\epsilon$ preserves every strict sign on these representatives. The points constructed for $B_\epsilon V$ therefore work for every original pair, using the representative of the sign pattern of $z'-z$. The zeros are unrestricted. If $V\cap\orth=\{0\}$, use $V+\R\mathbf 1$ of dimension $r+1$ instead. This also covers $r=0$.

For the converse, given any admissible $p_i$ and weights $c_i>0$, the map
\[
 T_c:V\longrightarrow\R^k,\qquad T_c z=\sum_i c_i z_i(1,p_i)
\]
is injective. For $z\ne0$ pair $T_c z$ with the coefficients of a separator for $\mathbf 1,2^z$. The result $\sum_i c_i z_iL(p_i)$ is strictly positive. Thus $k\ge r$. When the orthant is missed, take $c=\rho$ from Proposition~\ref{prop:miss}. The first component of $T_c$ then vanishes identically, so $k\ge r+1$.
\end{proof}

\subsection{A sufficient condition involving orders of differences}

We say that $(b_0,\ldots,b_n)$ \emph{refines} $(a_0,\ldots,a_n)$ if $a_i<a_j$ implies $b_i<b_j$ for every $i,j$. Ties may be split.

\begin{theorem}[Order refinement]\label{thm:orders}
Let $p_i$ be as in Conjecture~\ref{conj:sign}. Suppose that there are strictly increasing real functions $\varphi_i$ on the respective sets of side lengths such that, for each $\ell,\ell'\in\Lambda$, the list
\[
 (0,L(p_1),\ldots,L(p_n))
 \quad\text{refines}\quad
 (0,\varphi_1(\ell'_1)-\varphi_1(\ell_1),\ldots,
          \varphi_n(\ell'_n)-\varphi_n(\ell_n))
\]
for some affine $L$ depending on the pair. Then \eqref{eq:signbound} holds.
\end{theorem}

The proof in Section~\ref{sec:upper} only uses finitely many side vectors at a time. The functions and points may even be chosen separately for each finite subfamily. For a strictly positive $v\in V$, \eqref{eq:normforms} gives the hypothesis with $\varphi_i(t)=\log_2(t)/v_i$ and $k=r$. The extra comparisons in Theorem~\ref{thm:orders} permit the use of a positive level of the differences that is determined by a first crossing of a dyadic product. Condition \eqref{eq:signs} only prescribes their signs. The general implication in Conjecture~\ref{conj:sign} remains unresolved here.

\subsection{Identical signs can give different sharp endpoints}

Consider $V=\{z\in\R^3:z_1+z_2+z_3=0\}$ and the strictly increasing bijection $g:\R\to(0,\infty)$
\[
 g(u)=
 \begin{cases}
  1+u,&u\ge0,\\
  (1-u)^{-1},&u<0.
 \end{cases}
\]
The families $2^V$ and $\Lambda_g=\{(g(z_1),g(z_2),g(z_3)):z\in V\}$ have identical coordinate comparison signs under the natural correspondence. For the former, the sharp exponent is two by Theorem~\ref{thm:real-rank}. For the latter it is one.

Indeed, for $z\ne0$ a coordinate of largest magnitude has an oppositely signed coordinate of magnitude at least half as large. Hence some pair of sides satisfies $1/2\le\ell_i\ell_j\le2$, also true at $z=0$. Increase $\ell_j$ to $2/\ell_i$ at volume cost at most four. For each pair put $W_{ij}=\{w:w_i+w_j=0\}$. The enlarged family has side vectors in $2^{W_{ij}}$ with the $j$th length multiplied by two. A diagonal change of variables preserves the weak constant, and this plane has rank two and contains the remaining coordinate vector. Using $\Phi_1(4u)\lesssim\Phi_1(u)$ and summing the three bounds from \eqref{eq:real-rank} gives the weak $\Phi_1$ estimate.

For sharpness the first two sides are arbitrary. Lift the finite planar tests of Theorem~\ref{thm:center} for $\R^2$ by choosing the required third side for each witness. Take the input $E_m\times(-H,H)$ with $H$ larger than every chosen third side. At each height in $(-H/2,H/2)$ center the third interval there. It lies in $(-H,H)$, so the planar averages are unchanged and at least half of the planar halo ratio survives. This forces exponent one. Thus identical sign data can determine a common admissible bound while the optimal exponents of the individual families differ.

\section{Proof of the maximal estimates}\label{sec:upper}
We work with Lebesgue measure and successive bisections of rectangles. We first select a sparse family. For each selected rectangle we factor its finer averages into ratios of child to parent averages. Two operations control the interaction of distinct orders of bisection. The first integrates a product of ratios over a common refinement. The second uses local averages of translated functions to bound large products while retaining the required intersection integrals. Projection and summation then give the endpoint.

\subsection{Dyadic rectangles and sparse selection}\label{subsec:finite-orders}
Use the partitions $\mathcal D_{\mathbf d}$ of $I^n$ from Section~\ref{sec:sharp}. Fix nonnegative integers $N_i$ and take a nonnegative step function $f$ constant on each rectangle of $\mathcal D_{\mathbf N}$, $\mathbf N=(N_i)_i$. A subdivision is indexed by a pair $e=(i,j)$ with $1\le i\le n$, $1\le j\le N_i$. It bisects coordinate $i$ at generation $j$. The shape of depth $\mathbf d$ is encoded by
\[
 P(\mathbf d)=\{(i,j):1\le j\le d_i\}.
\]
A set $D$ of subdivisions that contains all preceding generations in each of its coordinates is called a shape. Denote the corresponding partition by $\mathcal D_D$ and the average of $f$ on its cells by $F_D=\mathcal A_{\mathbf d} f$ when $D=P(\mathbf d)$. Write $F_R=|R|^{-1}\int_R f$ for the scalar average on $R$. The union of two shapes gives their common refinement.

Let $[n]=\{1,\ldots,n\}$. The integer $r$ in the finite estimate denotes the dimension of a system of forms. It need not be specified by the space in Section~\ref{sec:one}. Let $z$ run over a finite nonempty index set. Prescribe integer depths $0\le d_i(z)\le N_i$ with shape $P(z)=P(\mathbf d(z))$, and numbers $u_i(z)\in\R$ such that
\begin{equation}\label{eq:order-finite}
 d_i(z)<d_i(z')\quad\Longrightarrow\quad u_i(z)<u_i(z').
\end{equation}
Fix $1\le r\le n$ and linear forms $b_i=(1,b_i')$ spanning the dual of $\R^r$. For every ordered pair $z,z'$ require that some $h\in\R^r$ satisfy
\begin{equation}\label{eq:refine}
 (0,b_1(h),\ldots,b_n(h))\ \text{refines}\ (0,\delta_1,\ldots,\delta_n),
 \qquad \delta_i=u_i(z')-u_i(z).
\end{equation}
Refinement of lists has the meaning in Section~\ref{sec:sign}. In the linear case $u_i(z)=b_i(z)$ take $h=z'-z$. The numbers $u_i$ order the bisections. The forms $b_i$ enter only in the projection in Section~\ref{subsec:cap-sum}.

\begin{proposition}\label{prop:finite-cap}
Under \eqref{eq:order-finite} and \eqref{eq:refine}, for every $f$ as above and $\lambda>0$,
\[
 \big|\{x\in I^n:\max_z F_{P(z)}(x)>\lambda\}\big|
 \le C_n\int_{I^n}\Phi_{r-1}(f/\lambda)\dd x .
\]
The constant is uniform in the forms, the index set, the depths and the gaps between consecutive cuts.
\end{proposition}

\step{Ordering the bisections}
Keep one index for each distinct shape. For each $e=(i,j)$ choose a threshold $c_e$, strictly increasing in $j$ for fixed $i$, so that
\[
 e\in P(z)\quad\Longleftrightarrow\quad t_z(e):=c_e-u_i(z)<0.
\]
By \eqref{eq:order-finite} the largest value $u_i$ excluding a given subdivision is strictly below the smallest including it. A missing bound leaves the gap open on that side. Consecutive subdivisions with identical inclusion data can be ordered in the same open gap. Avoiding finitely many affine hyperplanes makes the numbers $t_z(e)$ nonzero and pairwise distinct at each $z$. Order the remaining subdivisions after $P(z)$ by increasing positive $t_z(e)$. Each step bisects all current cells along one coordinate.

\step{Selection and grouping}
Process the dyadic rectangles of the given shapes with average above $\lambda$ in any order, retaining one whenever at least half its measure lies outside the preceding retained union. Each rejected rectangle has at least half its measure in the final retained union $U$.

Write $M_{\rm str}$ for the maximum of dyadic averages of the absolute value over all shapes in the grid up to depth $\mathbf N$. In one coordinate the maximal dyadic intervals of average above $t$ are disjoint. Thus for its maximal operator $M$ and $g\ge0$,
\[
 t|\{Mg>t\}|\le\int_{\{Mg>t\}}g\dd x.
\]
Integrating against $qt^{q-2}\dd t$ and applying H\"older gives $\|Mg\|_q\le q\|g\|_q/(q-1)$ for $q>1$. By Fubini and positivity, $M_{\rm str}$ is bounded by the composition of the $n$ one-coordinate operators. The original union lies in $\{M_{\rm str}\1_U\ge1/2\}$, and hence has measure at most $4^{n+1}|U|$ by the $L^2$ estimate.

Group the retained rectangles by
$\Lambda<F_R\le 2\Lambda$, $\Lambda=2^j\lambda$, $j\ge0$.
Here $\Lambda$ denotes a scalar height. Fix one nonempty group $\mathcal G$, and put $S_*=\sum_{R\in\mathcal G}|R|$ and $h=\sum_{R\in\mathcal G}\1_R$. There are disjoint sets $E_R\subset R$ with $|E_R|\ge |R|/2$, namely the parts newly covered at selection.

\begin{lemma}[Weighted intersections]\label{lem:weighted}
Let $K\ge1$ and let each $R$ carry a weight $0\le q_R\le K$ with $\int_R q_R\dd x=|R|$. Then
\[
 \sum_{R,S\in\mathcal G}\int_{R\cap S}q_R\dd x
 \lesssim_n (1+\log K)^n S_* .
\]
\end{lemma}
\begin{proof}
For $p\ge2$, pairing $h$ against $g\ge0$ gives
$\int hg\dd x\le 2\int_{\cup E_R} M_{\rm str} g\dd x$, so
$\|h\|_p\le2p^n S_*^{1/p}$. The factor $p^n$ comes from duality: the test function $g$ is estimated in $L^{p'}$, where the strong dyadic maximal operator has norm at most $((p')')^n=p^n$. Put $H=\sum_R q_R\1_R$. Then
$\|H\|_1=S_*$ and $\|H\|_2\le K\|h\|_2$.
Interpolation between $L^1$ and $L^2$ with parameter $2/p$ gives $\|H\|_{p'}\lesssim_n K^{2/p}S_*^{1-1/p}$, $p'=p/(p-1)$. Use H\"older's inequality for $\int hH\dd x$ with $p=2+2\log K$.
\end{proof}

\subsection{Bisection ratios and common refinements}\label{subsec:twoorders}
Fix $R\in\mathcal G$ of shape $P=P(z)$. Let $e_1,\ldots,e_N$ be its remaining subdivisions in the order at $z$ and $i(a)$ the coordinate of $e_a$. On $R$ define
\[
 D_p=P\cup\{e_1,\ldots,e_p\},\qquad
 g_a=F_{D_a}/F_{D_{a-1}},\qquad
 Z_i(p)=\prod_{\substack{a\le p\\i(a)=i}}g_a .
\]
Take $g_a=1$ where the denominator vanishes. On the two halves of every parent cell the values of $g_a$ lie in $[0,2]$ and sum to two. Put $Z_B(p)=\prod_{i\in B}Z_i(p)$ for $B\subseteq[n]$, and $L(p)=Z_{[n]}(p)$. Empty products equal one.

\step{Cancellation on a parent cell}
For any cell $T$ of shape $D_p$ inside $R$,
\[
 \int_T Z_B(N)\dd x=\int_T Z_B(p)\dd x .
\]
Indeed, remove the factors at steps $N,N-1,\ldots,p+1$ in that order. At each step all earlier factors are constant on the parent, and the two halves have equal volume. The same argument works when a factor is replaced by one on any collection of its parent cells. In particular $\int_R Z_B(N)\dd x=|R|$.

Since $F_R>0$, telescoping gives $L(N)=f/F_R$ throughout $R$, including cells on which the first vanishing numerator makes the product zero. Where $f(x)>0$ write
\[
 l_i(R,x)=\log_2 Z_i(N),\quad l_B(R,x)=\sum_{i\in B}l_i(R,x),\quad
 \sum_i l_i(R,x)=\log_2(f(x)/F_R).
\]

\step{Removing small factors}
For $c=\log_2(4n)$ put
\[
 G_R=\{x\in R:f(x)>0,\ Z_i(p)\ge2^{-c}\ \text{for all }i,p\}.
\]
For fixed $i$ collect the first cells $T$ at which $Z_i(p)<2^{-c}$, so that the inequality failed on every preceding ancestor in this order. They are disjoint. For $B=[n]\setminus\{i\}$, cancellation on each such cell gives
\[
 \int_T f\dd x=F_R\int_T L(p)\dd x
 \le 2^{-c}F_R\int_T Z_B(p)\dd x
 = 2^{-c}F_R\int_T Z_B(N)\dd x .
\]
Summing over $T$ costs at most $2^{-c}F_R|R|$. Summing over $i$ leaves $\int_{G_R} f\dd x\ge3F_R|R|/4$.

\step{Two orders}
For an intersecting $S\in\mathcal G$ with shape $Q=P(z')$, we have $t_z(e)-t_{z'}(e)=\delta_i$ for every subdivision in coordinate $i$. In particular,
\begin{equation}\label{eq:required-cuts}
 e_a\in Q\setminus P\quad\Longleftrightarrow\quad
 0<t_z(e_a)<\delta_{i(a)} .
\end{equation}
For $\theta\ge0$ choose an index set $A$ satisfying
\begin{equation}\label{eq:cut}
 \{i:\delta_i>\theta\}\subseteq A\subseteq\{i:\delta_i\ge\theta\},
 \qquad B=[n]\setminus A,\quad p=\#\{a:t_z(e_a)\le\theta\}.
\end{equation}
Ties may be assigned to either side. Here and below $A$ in a cut denotes a set of coordinates. On $R\cap S\cap\{f>0\}$ put $J_A=l_A(S,x)-l_A(R,x)$, also written $J_A(R,S;x)$. Expressions $f2^{J_A}$ are set to zero where $f=0$.

\begin{lemma}[Comparison on a common refinement]\label{lem:mixedcap}
For every cell $T$ of shape $D_p\cup Q$ inside $R\cap S$,
\begin{equation}\label{eq:cellmix}
 \int_T f\,2^{J_A}\dd x\le F_R\int_T Z_B(p)\dd x .
\end{equation}
On the right the products are taken in the order at $R$.
\end{lemma}
\begin{proof}
Use superscripts $R,S$ when needed to distinguish the orders and let $N_S$ be the number of remaining subdivisions of $S$. On $T$,
\[
 f2^{J_A}/F_R\le Z_B^R(N)\,Z_A^S(N_S).
\]
This is equality where $f>0$ by telescoping. The inequality at zeros follows from nonnegativity.

Every subdivision of $D_p$ in $A$ already belongs to $Q$ since $t_z(e)\le\theta\le\delta_i$ implies $t_{z'}(e)\le0$, and zero was excluded. Every subdivision of $Q$ in $B$ already belongs to $D_p$ since $t_{z'}(e)<0$ and $\delta_i\le\theta$. Thus the factors beyond $Z_B^R(p)$ in the displayed product correspond exactly to the bisections still to be performed on $T$. Use key $t_{z'}(e)+\theta$ for the factors in $A$ and $t_z(e)$ for those in $B$. All these keys exceed $\theta$.

In increasing key order every required predecessor is present. For a remaining $A$ factor at $e$, any $B$ predecessor $e'$ of its original order, in coordinate $j$, satisfies
\[
 t_z(e')=t_{z'}(e')+\delta_j\le t_{z'}(e')+\theta<t_{z'}(e)+\theta.
\]
For a $B$ factor at $e$, a preceding $A$ subdivision $e'$ is already present or has key $t_z(e')-\delta_j+\theta\le t_z(e')<t_z(e)$. Within each group the order is preserved, and equal keys can be taken in either order.

In particular every current parent is a subrectangle of the original parent of its factor and has the same interval in the coordinate being bisected. Extra subdivisions have only shortened other sides. The two child values therefore still sum to two. Integrating in reverse order removes every remaining factor, leaving exactly the integral of $Z_B^R(p)$ on $T$.
\end{proof}

\subsection{Local symmetrization and intersection bounds}\label{subsec:localavg}

For the order at $R$ define
\begin{equation}\label{eq:exposure}
 D(R,S;x)=\max\bigl(\{0\}\cup
 \{\log_2 Z_{i(a)}(a):e_a\in Q\setminus P\}\bigr).
\end{equation}
Put $D^*=\max\{D(R,S;x),D(S,R;x)\}$ on the intersection and use $\log_2 0=-\infty$ here. In each coordinate the subdivisions in $Q\setminus P$ form an initial segment of those remaining after $P$. These are precisely the additional bisections required to cut $R$ down to $R\cap S$.

\step{Averaging across a bisection}
At step $a$, write $e_a=(i,j)$. On each parent of shape $D_{a-1}$ in $R$, let $\sigma_a$ interchange the two halves by translation through $2^{-j}$ in coordinate $i$, to the right on the left half and to the left on the right half. This is a volume-preserving involution. If $H_a$ is any union of these parents, the local averaging operator
\[
 T_a h=h+\tfrac12\1_{H_a}(h\circ\sigma_a-h)
\]
is positive and preserves integrals on $R$. It acts as the identity off $H_a$ and removes the antisymmetric part on $H_a$. For $a$ with $e_a\notin Q\setminus P$, $\sigma_a$ preserves $R\cap S$ because the $i$th depth of $S$ is less than $j$. These elementary facts give the following uniform estimate.

\begin{lemma}[Local dyadic symmetrization]\label{lem:symmetry}
Fix $R$ and $W\ge0$. Choose sets $U_a$ that are unions of parents of shape $D_{a-1}$ in $R$. Require that at every $x\in R$, in each coordinate, the steps with $x\in U_a$ form an initial segment of the steps of that coordinate. Set
\[
 \omega=\prod_{a=1}^N \bigl(1+\1_{U_a}(g_a-1)\bigr),\qquad
 H_a=U_a\cap\bigl\{\max_{0\le b<a}Z_{i(a)}(b)>2^W\bigr\}.
\]
Use these $H_a$ in the preceding operators. Then $q=T_1T_2\cdots T_N\omega$, with $T_N$ applied first, satisfies
\[
 0\le q\le 2^{n(W+1)},\qquad \int_R q\dd x=|R|.
\]
For every intersecting $S$ of shape $Q$ we have
\[
 \int_{(R\cap S)\setminus\bigcup_{a:\,e_a\in Q\setminus P} H_a}\omega\dd x
 \le \int_{R\cap S}q\dd x .
\]
The same $q$ works for all $S$.
\end{lemma}
\begin{proof}
Every $H_a$ is a union of parents at step $a$. Cancellation on successive parents gives $\int_R\omega=|R|$, and the operators preserve this integral. Write
\[
 s_a=1+\1_{H_a}(g_a-1),\qquad
 v_a=1+\1_{U_a\setminus H_a}(g_a-1).
\]
We have $\omega=(\prod_a v_a)(\prod_a s_a)$, even when some factors vanish. In each coordinate the factors retained in $\prod_a v_a$ form an initial segment extending at most through the first strict crossing of $2^W$ by the corresponding product $Z_i$. Just before the last retained step the product is at most $2^W$, and the last factor is at most two. An empty segment contributes one. Hence
\[
 0\le\omega\le 2^{n(W+1)}\prod_{a=1}^N s_a .
\]
Since $T_a s_a=1$ and each earlier $s_j$ is constant on the parents of step $a$,
\[
 T_a\Bigl(\prod_{j\le a} s_j\Bigr)=\prod_{j<a} s_j.
\]
Successive application from $a=N$ down to $1$ and positivity give the pointwise bound on $q$. No commutation of the operators is used.

For the integral estimate put $C_0=R\cap S$ and, in increasing order of $a$, delete $H_a$ from $C_{a-1}$ if $e_a\in Q\setminus P$. Denote the result by $C_a$, taking $C_a=C_{a-1}$ at all other steps. For every $h\ge0$,
\[
 \int_{C_{a-1}}T_a h\dd x\ \ge\ \int_{C_a}h\dd x .
\]
At a deletion this follows from $T_a h=h$ on $C_a$ and positivity. Otherwise $\sigma_a$ preserves $R\cap S$ as above. It preserves each earlier $H_j$ because $H_j$ is a union of earlier parents. It thus preserves $C_{a-1}$, giving equality by change of variables. Apply the inequality for $a=1,\ldots,N$ with $h=T_{a+1}\cdots T_N\omega$. This proves the assertion, with the empty composition interpreted as the identity.
\end{proof}

\step{Why the order matters}
Take $R=[0,1)$, $N=3$, $W=0$ and $f=8\1_{[0,1/8)}$. Use $U_1=U_2=R$ and $U_3=[0,1/4)$. Then $\omega=f$, $H_1=\varnothing$, $H_2=[0,1/2)$ and $H_3=[0,1/4)$. In the prescribed order $T_3$ first gives $4\1_{[0,1/4)}$, and $T_2$ then gives $2\1_{[0,1/2)}$. Reversing the order leaves the value four on $[1/4,3/8)$, violating the bound $2^{n(W+1)}=2$.

\begin{lemma}[Intersection estimates]\label{lem:cap-tests}
Fix $R$ and $W\ge0$. The weights on the right below satisfy the conclusions of Lemma~\ref{lem:symmetry} and can be chosen without reference to $S$.
\begin{enumerate}[label=\textup{(\roman*)}]
\item Fix $A\subseteq[n]$, let $B=[n]\setminus A$ and consider all pairs for which \eqref{eq:cut} holds at some $\theta\ge0$. Then
\begin{equation}\label{eq:jump-cost}
 \int_{R\cap S\cap\{D(R,S)\le W\}} f\,2^{J_A}\dd x
 \le F_R \int_{R\cap S}q_{R,B,W}\dd x .
\end{equation}
\item Fix a coordinate $i$ and $0\le w<W$. Let $\tau_i(x)$ be the least $a$ with $Z_i(a)>2^w$, or infinity if none exists. For $p$ with $i(p)=i$ and $e_p\in Q\setminus P$ put $A_p=\{j:\delta_j\ge t_z(e_p)\}$. Summing over these $p$ only gives
\begin{equation}\label{eq:cross-cost}
 \sum_p
 \int_{R\cap S\cap\{\tau_i=p,\ D(R,S)\le W\}}
 f\,2^{J_{A_p}}Z_{A_p}(p)\dd x
 \le F_R\int_{R\cap S}q_{R,i,w,W}\dd x .
\end{equation}
\end{enumerate}
\end{lemma}
\begin{proof}
The set $\{D(R,S)\le W\}$ need not be a union of cells at the comparison depth. In each part we enlarge the domain to such a union before applying \eqref{eq:cellmix}.

\step{Fixed coordinates}
In Lemma~\ref{lem:symmetry} use $U_a=R$ for $i(a)\in B$ and $U_a=\varnothing$ otherwise. Thus $\omega=Z_B(N)$. Denote the resulting weight by $q_{R,B,W}$. Form $C_N$ as in that lemma. On $\{D(R,S)\le W\}$ every required subdivision has all earlier products of its coordinate at most $2^W$, by the initial-segment property. Therefore the domain on the left of \eqref{eq:jump-cost} lies in $C_N$.

For the chosen $\theta$, all required subdivisions in $B$ occur by step $p$, and there are no deletions in $A$. It follows that $C_N$ is a union of cells of shape $D_p\cup Q$. On these cells \eqref{eq:cellmix} gives
\[
 \int_{C_N} f2^{J_A}\dd x
 \le F_R\int_{C_N}Z_B(p)\dd x
 = F_R\int_{C_N}Z_B(N)\dd x .
\]
For the equality, start with a cell of shape $D_p\cup Q$ and perform the remaining bisections of the order at $R$, skipping those already in $Q$. The skipped steps after $p$ are all in $A$. Each subsequent $B$ factor has its original two values on equal halves, since the extra bisections affected only other coordinates. Reverse integration cancels these factors. The integral estimate of Lemma~\ref{lem:symmetry} now gives \eqref{eq:jump-cost}.

\step{First crossing in one coordinate}
Use $U_a=\{x\in R:\tau_i(x)\ge a\}$, a union of parents since this condition uses steps strictly before $a$. The factors are included through the crossing step. Thus $\omega=L(\min\{\tau_i,N\})$, and the same weight $q_{R,i,w,W}$ serves every $p$ and $S$.

For an index $p$ of the sum put $V_p=C_p\cap\{\tau_i=p\}$. The domain of the corresponding summand is contained in $V_p$. Moreover $V_p\subset C_N$, since $V_p\cap U_a=\varnothing$ for $a>p$. The sets $V_p$ are disjoint unions of cells of shape $D_p\cup Q$. At $\theta=t_z(e_p)>0$ the cut \eqref{eq:cut} gives exactly this $p$ and permits $A=A_p$. The factor $Z_{A_p}(p)$ is constant on each such cell, so \eqref{eq:cellmix} yields
\[
 \int_{V_p} f2^{J_{A_p}}Z_{A_p}(p)\dd x
 \le F_R\int_{V_p}L(p)\dd x=F_R\int_{V_p}\omega\dd x .
\]
The $V_p$ are pairwise disjoint because the first crossing is unique. Sum before applying the integral estimate of Lemma~\ref{lem:symmetry} on $C_N$. This proves \eqref{eq:cross-cost}.
\end{proof}

In particular the sums of either left side over ordered pairs of $\mathcal G$ are bounded by
\begin{equation}\label{eq:cap-poly}
 C_n(1+W)^n\Lambda S_* .
\end{equation}
For (i) sum separately for each fixed $B$, allowing every admissible subset once per pair. For (ii) sum separately for each $i$ at the given $w$. Apply Lemma~\ref{lem:weighted} with $K=2^{n(W+1)}$. There are at most $2^n$ subsets and $n$ coordinates. In particular (i) includes $A=\varnothing$, by taking $\theta$ greater than every shift, in which case $J_A=0$.

\subsection{Projection and summation over the first crossing}\label{subsec:cap-sum}
For now allow the constants to depend on the forms. Identify each $b_i$ with its coefficient vector $(1,b_i')$. For $x\in G_R$ form the projected label
\[
 \pi_R(x)=\sum_{i=1}^n l_i(R,x)b_i\in\R^r .
\]
Use the fixed half-open grid $m+[0,1)^r$, $m\in\Z^r$, in these coordinates. We say that a pair agrees at $x$ if $x\in G_R\cap G_S$ and $\pi_R(x),\pi_S(x)$ belong to the same cube.

\begin{lemma}[A positive combination of comparisons]\label{lem:ordergap}
For each ordered pair with some nonzero shift there is a list of at most $n$ comparisons $J_\nu$, each given by a cut \eqref{eq:cut} in one of the two orientations. The list includes every nonempty set $\{i:\delta_i\ge a\}$ with $a>0$ in the forward orientation and every nonempty $\{i:\delta_i\le-a\}$ with $a>0$ in the reverse orientation. There are coefficients $\gamma_\nu>0$, bounded above and away from zero in terms of the system of forms only, such that on the agreement set
\[
 \left|\sum_\nu\gamma_\nu J_\nu\right|\le C .
\]
\end{lemma}
\begin{proof}
For each realizable weak ordering of $0,b_1(h),\ldots,b_n(h)$, including its ties, fix one realizing vector $h$. Choose such an ordering refining $0,\delta_1,\ldots,\delta_n$ by \eqref{eq:refine} and set $\beta_i=b_i(h)$. If $0<a_1<\cdots<a_s$ are the distinct positive values of $\beta_i$, use $J_{\{i:\beta_i\ge a_j\}}(R,S;x)$ with coefficient $a_j-a_{j-1}$, where $a_0=0$. Do the same with $-\beta_i$ and $J_A(S,R;x)$ for the reverse orientation.

Each forward set $A$ is admissible at $\theta=\min_{i\in A}\delta_i\ge0$. Indeed, a negative shift forces a negative $\beta_i$, and $\delta_l>\theta$ forces $\beta_l$ above the value at any minimizing index in $A$. Conversely, on any nonempty $A=\{i:\delta_i\ge a\}$ with $a>0$, all $\beta_i$ are positive and strictly above all values off $A$. Hence $A$ occurs in the list, even if ties in the shifts have split. Replacing both lists of values by their negatives proves the reverse assertions.

Expanding the sums gives
\[
 \sum_\nu\gamma_\nu J_\nu
 =\sum_i\beta_i\big(l_i(S,x)-l_i(R,x)\big)
 =\langle\pi_S(x)-\pi_R(x),h\rangle .
\]
This is bounded on one cube. There are only finitely many chosen vectors and positive gaps.
\end{proof}

\begin{proposition}[Projected pair bound]\label{prop:pair-cap}
With one fixed group as above,
\begin{equation}\label{eq:projected-pair}
 \sum_{R,S\in\mathcal G}\int_{\{x:\,R,S\ \mathrm{agree\ at}\ x\}}f\dd x
 \lesssim_{(b_i)} \Lambda S_* .
\end{equation}
\end{proposition}
\begin{proof}
For $D^*=0$ use \eqref{eq:jump-cost} with $A=\varnothing$ and $W=0$. This also covers identical shapes. For the rest, split into
\[
 w<D^*\le w+1=W,\qquad w=0,1,2,\ldots .
\]
At an agreeing pair in this band orient the pair, interchanging $R,S$ if needed, so that $D(R,S)>w$. By \eqref{eq:exposure}, for some coordinate $i$ its first strict crossing $\tau_i=p$ above $2^w$ occurs at a subdivision in $Q\setminus P$. Indeed, all earlier subdivisions in that coordinate after $P$ are also required. Put $\theta=t_z(e_p)$. The set $A_p$ of Lemma~\ref{lem:cap-tests} is nonempty and consists of all indices above or at a strictly positive shift level, by taking the least value of $\delta_j$ at least $\theta$. It therefore occurs in Lemma~\ref{lem:ordergap}, say at index $\nu_0$. Since $x\in G_R$,
\[
 Z_{A_p}(p)\ge 2^{w-nc}.
\]
The change in the weighted sum in Lemma~\ref{lem:ordergap} is at least $\gamma_{\nu_0}(w-nc)$ when $\log_2 Z_{A_p}(p)$ is added to $J_{\nu_0}$. Dividing by the sum of the positive coefficients and using that a maximum dominates its weighted average gives constants $\eta>0$, $C<\infty$ such that
\begin{equation}\label{eq:bonus}
 2^{\eta w-C}
 \le \sum_\nu 2^{J_\nu} + 2^{J_{A_p}}Z_{A_p}(p).
\end{equation}
Here $\eta$ can be the minimum of $\gamma_\nu/\sum_\rho\gamma_\rho$ over the nonzero orderings. In particular, small numerical separations between actual shifts do not enter this estimate.

Multiply \eqref{eq:bonus} by $f$. Each term in the first sum is covered by \eqref{eq:jump-cost} in its own orientation, since both one-sided values of $D$ are at most $W$. Enlarge the last term to the sum in \eqref{eq:cross-cost} over all eligible crossing indices, coordinates and both orientations, retaining both the first-crossing indicator and the condition $D(R,S)\le W$ in the orientation being used. Interchanging the two entries costs at most a factor of two in the ordered sum. All terms are nonnegative, so dropping agreement and the unused reverse constraint can only enlarge the integrals. By \eqref{eq:cap-poly}, the contribution of this band to \eqref{eq:projected-pair} is at most
\[
 C\,2^{-\eta w}(2+w)^n\Lambda S_* .
\]
The series converges independently of the largest values of $f$ and the number of tested shapes.
\end{proof}

\begin{proof}[Proof of Proposition~\ref{prop:finite-cap}]
Let $H_0=\sum_R\1_{G_R}$ and $T=1+\log_2^+(f/\Lambda)$, with $T=1$ where $f=0$. On $G_R$ we have $f\ge 2^{-nc}\Lambda$ and $-c\le l_i(R,x)\le T+nc$. The first component of $\pi_R$ is $\log_2(f/F_R)$, in an interval of length one at a fixed $x$. Each other component has magnitude $O_{(b_i)}(T)$. Hence at most $C T^{r-1}$ cubes occur at $x$. With $m_Q(x)$ denoting their multiplicities, Cauchy--Schwarz gives
\[
 H_0^2\le C T^{r-1}\sum_Q m_Q^2,\qquad
 \int f\,H_0^2/T^{r-1}\dd x\le C\Lambda S_*
\]
by Proposition~\ref{prop:pair-cap}. The good sets have $\int f H_0\dd x\ge 3\Lambda S_*/4$. Set $E_*=\{f\ge 2^{-nc}\Lambda\}$. Since $H_0$ vanishes off $E_*$, a second application of Cauchy--Schwarz gives
\[
 (3\Lambda S_*/4)^2\le
 \left(\int fH_0\dd x\right)^2
 \le\left(\int fH_0^2/T^{r-1}\dd x\right)\left(\int_{E_*} fT^{r-1}\dd x\right).
\]
Cancelling $\Lambda S_*$ yields
\[
 S_*\le \frac C\Lambda
 \int_{\{f\ge 2^{-nc}\Lambda\}} f(1+\log_2^+(f/\Lambda))^{r-1}\dd x .
\]
Sum over $\Lambda=2^j\lambda$, using $\sum_{j\ge0}2^{-j}=2$, and apply the original sparse selection estimate. For $\Lambda\ge\lambda$ we have $\log_2^+(f/\Lambda)\le(\log 2)^{-1}\log^+(f/\lambda)$, so the summed estimate has the stated form.

\step{Uniformity in the forms} To make the constant dimensional, record the set of weak orderings of $0,b_1(h),\ldots,b_n(h)$ realized as $h$ varies. For fixed $n,r$ only finitely many such records exist because there are finitely many weak orderings. Choose a single spanning normalized system $\widetilde b_i=(1,\widetilde b_i')$ for each realizable record. Keep the original numbers $u_i(z)$ for the orders of subdivision, cuts, shifts and ratios of averages. Use only the representative forms for $\pi_R$ and the vectors and gaps in Lemma~\ref{lem:ordergap}. Each chosen refining weak order is realized by the representative system. The lemma needs no simultaneous realization of different pairs by one family of parameters. The first component is still the total, and the cube count is still at most $C_{\widetilde b}T^{r-1}$ for the chosen representative. Taking maxima over the finite list of representatives and $r\le n$ proves the assertion.
\end{proof}

\subsection{Transfer to Euclidean rectangles}\label{subsec:realtransfer}
\step{Dyadic grids}
In each coordinate use the two grids with cells
\[
 2^p\bigl([m,m+1)+(-1)^p\delta\bigr),
 \quad m,p\in\Z,\qquad \delta\in\{0,1/3\}.
\]
Each grid is nested since $3\delta$ is integral. Choose $m_i=\lfloor\log_2(3\ell_i)\rfloor+1$, so $3\ell_i<2^{m_i}\le6\ell_i$. At this scale the two boundary sets are at distance $2^{m_i}/3$ from one another. An interval of length $\ell_i$ lies in a cell of at least one of the two grids. Taking products covers every rectangle at volume cost at most $6^n$.

In the window $|m_i|\le K$ with $K\in\Z_{\ge0}$, each covering rectangle lies in a grid cube of side $2^K$, up to boundaries of measure zero. Bisect each coordinate $2K$ times. Translation and dilation of the top cube onto $I^n$ preserve averages. A covering side at scale $m_i$ then has dyadic depth $K-m_i$. For each tuple of rounded lengths use one original length vector producing it. Increasing $K$ exhausts the available lengths. All statements about Lebesgue measure are unaffected by the countable union of grid boundaries.
\step{A common transfer argument}
Suppose that for this finite collection of rounded shapes the depths satisfy Proposition~\ref{prop:finite-cap} with parameter $r$. On each top cube take the step function to be the average of $6^n|f|/\lambda$ on the smallest cells. If an original average exceeds $\lambda$, the covering average of the rescaled input exceeds one. Apply the proposition at threshold one and use Jensen's inequality on each smallest cell. Indeed $\Phi_{r-1}$ is convex, as is clear on either side of one by differentiation, with right derivative at one at least the left derivative. Sum over the disjoint top cubes of each grid and the $2^n$ grids. Since $\Phi_{r-1}(6^nt)\le C_n\Phi_{r-1}(t)$, the resulting estimate is uniform in $K$. If the window contains no shapes, its level set is empty. Increasing $K$ gives the desired estimate by continuity from below. It suffices throughout to consider a finite right-hand side, which implies $f\in L^1$.

\begin{proof}[Proof of Theorem~\ref{thm:orders}]
For each chosen shape $z$, let $\ell(z)$ be its representative side vector. Take $r=k$, $b_i=(1,p_i)$ and $u_i(z)=-\varphi_i(\ell_i(z))$. Affine spanning gives linear spanning of the forms. Increasing a depth forces a strict decrease in its length, giving \eqref{eq:order-finite}. Apply the hypothesis to the reversed pair of lengths to obtain \eqref{eq:refine}. The common transfer argument proves \eqref{eq:signbound}. Only these finitely many comparisons are used at each $K$.
\end{proof}

\begin{proof}[Completion of Theorem~\ref{thm:real-rank}]
Restore $r=\dim V$. Suppose first that $0\ne v\in V\cap\orth$. Use the vectors $z=-(\log_2\ell_i)_i\in V$. Let $a_i$ be the coordinate forms on $V$, and choose $a\in V^*$ with $a(v)=1$. The $a_i$ span $V^*$ and a strict increase of depth forces a strict increase of $a_i(z)$. For all sufficiently small $\epsilon>0$, the forms $a_i+\epsilon a$ still span $V^*$ and preserve all these required strict inequalities on this finite set. Set
\[
 b_i=\frac{a_i+\epsilon a}{v_i+\epsilon},\qquad u_i(z)=b_i(z).
\]
In coordinates with first basis vector $v$ these forms have first component one. They satisfy \eqref{eq:order-finite}, and \eqref{eq:refine} holds with $h=z'-z$. Since Proposition~\ref{prop:finite-cap} is uniform in the forms, $\epsilon$ may depend on the chosen set. The transfer proves \eqref{eq:real-rank}, including fixed sides.

If $V\cap\orth=\{0\}$ then $V+\R\mathbf 1$ has dimension $r+1$ and contains a strictly positive vector. The associated family contains $\cR_A$, giving exponent $r$ by the preceding case. This argument includes rank zero. Finally, apply \eqref{eq:real-rank} to $\1_E$ at $1/t$ and combine with Section~\ref{sec:sharp} to obtain \eqref{eq:halo}.
\end{proof}


\paragraph{Declaration of AI use}
During the preparation of this manuscript, the authors used ChatGPT to assist with mathematical computations, checking of parts of the proofs, and language editing. The authors take full responsibility for the mathematical arguments and the final content of the manuscript.

\paragraph{Acknowledgments}
J. Chen, D. Fan, and J. Zhao are partially supported by the National Key R\&D Program of China under Grant No. 2022YFA1005703. Additional support is provided by the National Natural Science Foundation of China under Grant No. 12571109 (J. Chen, D. Fan and J. Zhao) and Grant No. 12371105 (D. Fan).


\bigskip

\noindent Fengyou Sun, School of Computer Science and Technology, Zhejiang Normal University, Jinhua 321004, China\\
Email address: \href{mailto:fengyou.sun@zjnu.edu.cn}{\texttt{fengyou.sun@zjnu.edu.cn}}.
\par\medskip

\noindent Jiecheng Chen, School of Mathematical Sciences, Zhejiang Normal University, Jinhua 321004, China\\
Email address: \href{mailto:jcchen@zjnu.edu.cn}{\texttt{jcchen@zjnu.edu.cn}}.
\par\medskip

\noindent Dashan Fan, Department of Mathematical Sciences, University of Wisconsin--Milwaukee, Milwaukee, WI 53211, USA.\\
Email address: \href{mailto:fan@uwm.edu}{\texttt{fan@uwm.edu}}.
\par\medskip

\noindent Junyan Zhao, School of Mathematical Sciences, Zhejiang Normal University, Jinhua 321004, China\\
Email address: \href{mailto:jyzhaomath@zjnu.edu.cn}{\texttt{jyzhaomath@zjnu.edu.cn}}.
\par


\begingroup\normalsize
\begin{thebibliography}{9}

\bibitem{CordobaFefferman1975}
A. Córdoba and R. Fefferman,
A geometric proof of the strong maximal theorem,
\emph{Ann. of Math. (2)} 102 (1975), no. 1, 95--100.
\href{https://doi.org/10.2307/1970976}{doi:10.2307/1970976}.

\bibitem{CordobaFefferman1977}
A. Córdoba and R. Fefferman,
On differentiation of integrals,
\emph{Proc. Natl. Acad. Sci. USA} 74 (1977), no. 6, 2211--2213.
\href{https://doi.org/10.1073/pnas.74.6.2211}{doi:10.1073/pnas.74.6.2211}.

\bibitem{FeffermanPipher2005}
R. Fefferman and J. Pipher,
A covering lemma for rectangles in $\R^n$,
\emph{Proc. Amer. Math. Soc.} 133 (2005), no. 11, 3235--3241.
\href{https://doi.org/10.1090/S0002-9939-05-07902-5}{doi:10.1090/S0002-9939-05-07902-5}.

\bibitem{JMZ1935}
B. Jessen, J. Marcinkiewicz and A. Zygmund,
Note on the differentiability of multiple integrals,
\emph{Fund. Math.} 25 (1935), 217--234.
\href{https://doi.org/10.4064/fm-25-1-217-234}{doi:10.4064/fm-25-1-217-234}.

\bibitem{Martikainen2026}
H. Martikainen,
The Zygmund conjecture and the geometry of multiparameter maximal operators,
preprint, 4 December 2026.
\href{https://arxiv.org/abs/2609.23895v3}{arXiv:2609.23895v3}.

\bibitem{Soria1986}
F. Soria,
Examples and counterexamples to a conjecture in the theory of differentiation of integrals,
\emph{Ann. of Math. (2)} 123 (1986), no. 1, 1--9.
\href{https://doi.org/10.2307/1971350}{doi:10.2307/1971350}.

\bibitem{companion}
F. Sun, D. Fan, J. Zhao and J. Chen,
\emph{Soria's conjecture on differentiation by rectangular bases}, 19 December 2026. \href{https://arxiv.org/abs/2612.32364v1}{arXiv:2612.32364v1}.

\bibitem{Stokolos2005}
A. Stokolos,
Zygmund's program: Some partial solutions,
\emph{Ann. Inst. Fourier (Grenoble)} 55 (2005), no. 5, 1439--1453.
\href{https://doi.org/10.5802/aif.2129}{doi:10.5802/aif.2129}.

\bibitem{Zygmund1967}
A. Zygmund,
A note on the differentiability of integrals,
\emph{Colloq. Math.} 16 (1967), 199--204.
\href{https://doi.org/10.4064/cm-16-1-199-204}{doi:10.4064/cm-16-1-199-204}.

\end{thebibliography}
\endgroup
\end{document}